\documentclass[12pt,a4paper]{article}
\usepackage{latexsym, amsmath, amsfonts, amsthm, amssymb}
\usepackage{times}
\usepackage{a4wide}
\usepackage{graphicx, tocloft}
\usepackage{mathrsfs}
\usepackage{mathtools}
\usepackage{url}
\usepackage[hidelinks]{hyperref}

\hypersetup{pdfauthor={Pierre Bizeul and Boaz Klartag},
            pdftitle={Gaussian-rate polynomial approximation for strongly log-concave measures}}

\def \RR {\mathbb R}

\def \EE {\mathbb E}

\def \one {{\mathbf 1}}

\def \eps {\varepsilon}
\def \vphi {\varphi}

\def \ind {\one}

\def \cP {\mathcal P}

\newtheorem{theorem}{Theorem}[section]

\newtheorem{lemma}[theorem]{Lemma}

\newtheorem{proposition}[theorem]{Proposition}

\theoremstyle{definition}
\newtheorem{remark}[theorem]{Remark}

\def \id {{\rm Id}}

\def \ent {{ \rm Ent}}

\def \var {{ \rm Var}\,}

\def \Law {{\rm Law}}
\newcommand{\arxiv}[1]{\href{https://arxiv.org/abs/#1}{arXiv:#1}}

\begin{document}

\title{Gaussian-rate polynomial approximation\\
for strongly log-concave measures}
\author{Pierre Bizeul \and Boaz Klartag}
\date{}
\maketitle

\begin{abstract} We study the problem of polynomial approximation in
$L^2(\mu)$ where $\mu$ is a $1$-strongly log-concave probability measure
on $\RR^d$, i.e., $\mu$ is more log-concave than the standard Gaussian measure. We show that any smooth function $f$ with
$\int |\nabla f|^2 d \mu \leq 1$ may be approximated in $L^2(\mu)$
by a polynomial of degree at most $m$ with an error of at most
$1/\sqrt{m+1}$, extending the well-known Gaussian case. We also discuss the relationship between more general rates of approximation and functional inequalities.
\end{abstract}

\section{Introduction}
\label{sec1}

\medskip
Let $\mu$ be a probability measure on $\RR^d$ and let $f \in L^2(\mu)$.
We are interested in how well $f$ can be approximated by polynomials.
We write
$$ E_m(\mu,f) = \inf_{P \in \cP_m} \| f-P \|_{L^2(\mu)}, $$
where $\cP_m$ is the space of polynomials on $\RR^d$ of total degree at most $m$.
For $m = 0$ we have $E_0(\mu,f)^2 = \var_{\mu}(f)$. In the case of the standard
Gaussian measure $\gamma$ on $\RR^d$, it is well known that for $f \in H^1(\gamma)$,
\begin{equation}  E_m(\gamma,f)^2 \leq \frac{1}{m+1} \int |\nabla f|^2 d \gamma . \label{eq_76} \end{equation}
Indeed, denoting by $f_k$ the sum of the terms of degree $k$ in the
Hermite expansion of $f$, we have
$$ E_m(\gamma,f)^2 = \sum_{k > m} \| f_k \|_2^2 \leq \frac{1}{m+1} \sum_{k \geq 1} k \| f_k \|_2^2
= \frac{1}{m+1} \int |\nabla f|^2 d \gamma . $$
In particular, equality holds for any Hermite polynomial of degree $m+1$.

\medskip
It is natural to ask how the rate of approximation depends on the measure $\mu$.
Consider the family of probability measures on the real line
$$ d \mu_\alpha(x) = \frac{1}{Z_\alpha} e^{-|x|^\alpha} dx, \qquad \qquad \alpha > 0 . $$
Polynomials are dense in $L^2(\mu_\alpha)$ if and only if $\alpha \geq 1$.
For $\alpha > 1$, the work of Freud \cite{Freud} and of Levin and Lubinsky
\cite{LL} yields the following sharp rate
\begin{equation}
E_m(\mu_\alpha,f)^2 \leq \frac{C_\alpha}{m^{2-2/\alpha}} \int |f'|^2 d \mu_\alpha
\qquad \qquad (m \geq 1). \label{eq_97}
\end{equation}
As $\alpha$ decreases to $1$,
the exponent $2-2/\alpha$ tends to zero. In fact, at $\alpha = 1$, no sequence
tending to zero, however slowly, can replace the factor
$C_\alpha m^{2/\alpha-2}$ in (\ref{eq_97}), as follows from the criterion below.

\medskip
From a qualitative standpoint, a theorem of Lubinsky \cite[Theorem 1.2]{LubCriterion} gives a
simple criterion for the existence of {\it some} rate of approximation in
dimension one. For a probability measure $d \mu(x) = e^{-V(x)} dx$ on the line, with
$V: \RR \rightarrow \RR$ convex, the criterion  amounts to the equivalence
\begin{equation}  \lim_{m \rightarrow \infty} \ \sup_{\int |f'|^2 d \mu \leq 1} E_m(\mu,f) = 0
\qquad \Longleftrightarrow \qquad
\lim_{|x| \rightarrow \infty} \frac{V(x)}{|x|} = \infty. \label{eq_1315} \end{equation}
From a quantitative standpoint, however, we are not aware of a comparably
simple criterion for a Gaussian-type rate of approximation as in (\ref{eq_76}),
even for log-concave measures on the line.

\medskip In view of the criterion (\ref{eq_1315}), one might be tempted to
speculate that  knowledge of the tails
$\mu \{ |x| \geq t \}$ of a log-concave distribution suffices to predict
the rate of approximation of Lipschitz functions by polynomials. This is plainly false,
as the following example from \cite{Exp} shows. Consider the probability measure $d \mu_1(x) = e^{-|x|} dx/2$
on $\RR$ and $d \nu(x) = e^{-x} dx$ on $[0,\infty)$. In both cases, one needs an additional weight in the Dirichlet energy
in order to obtain a uniform rate of approximation. We have
\begin{align}
\label{eq_1319} E_m(\nu,f)^2 &\leq \frac{1}{m+1} \int_0^\infty x |f'(x)|^2 e^{-x} dx, \\
\label{eq_1320} E_m(\mu_1,f)^2 &\leq \frac{C}{\log^2(m+2)} \int_{\RR} \log^2(e+|x|) \, |f'(x)|^2 d \mu_1(x).
\end{align}
Moreover, both estimates give the correct order of magnitude for the
approximation of $1$-Lipschitz functions by polynomials. Thus the worst-case errors
are of order $1/m$ and $1/\log^2 m$ for $\nu$ and $\mu_1$, respectively,
even though their tails $\mu_1 \{ |x| \geq t \} = \nu \{ |x| \geq t \} = e^{-t}$
are identical.

\medskip
In higher dimensions, one can use the tensorization principle established
in \cite{Exp} to obtain quantitative estimates for polynomial approximation of Lipschitz functions
in $L^2(\mu)$ for a product measure $\mu$ on $\RR^d$. Beyond the product
case, very few such quantitative estimates are known.

\medskip We say that a probability measure $\mu$ on $\RR^d$ is {\it $1$-strongly log-concave} or {\it more log-concave
than the Gaussian measure} if it is
log-concave with respect to the standard Gaussian measure in $\RR^d$. In other words,
$d \mu(x) = e^{-V(x)} dx$, where $V(x) = W(x) + |x|^2/2$ for some convex
$W: \RR^d \rightarrow \RR \cup \{+\infty\}$. When $V$ is smooth, this amounts to
$\nabla^2 V \geq \id$ pointwise in $\RR^d$.\footnote{In the smooth case, $\mu$ is $\kappa$-strongly log-concave when $\nabla^2 V \geq \kappa \cdot \id$.}

\medskip
Our main result is an extension of the Gaussian rate (\ref{eq_76}) to the
class of $1$-strongly log-concave probability measures, with the exact constant.

\begin{theorem}\label{thm_149}
Let $\mu$ be a $1$-strongly log-concave probability measure on $\RR^d$.
Then for any integer $m \geq 0$ and any $f \in H^1(\mu)$,
\begin{equation}  E_m(\mu,f)^2 \leq \frac{1}{m+1} \int_{\RR^d} |\nabla f|^2 d \mu . \label{eq_152} \end{equation}
\end{theorem}

\medskip
Here $H^1(\mu) \subseteq L^2(\mu)$ denotes the completion of $C_c^\infty(\RR^d)$ with respect to the seminorm
$$ \left( \int_{\RR^d} (f^2 + |\nabla f|^2) d \mu \right)^{1/2}. $$
See e.g. the Appendix of Barthe and Klartag \cite{BK} for more information.

\medskip
Probability measures that are $1$-strongly log-concave  are well studied and behave in many respects
like the Gaussian. A landmark result is Caffarelli's contraction theorem
\cite{Caf}, which asserts that any such probability measure is a contraction
of the standard Gaussian. Namely, there exists a $1$-Lipschitz map $T$ such
that $\mu = T_\# \gamma$. Using this, one may recover the case $m = 0$ of our
main result. However, this approach breaks down for $m \geq 1$ as $T$ has
no reason to preserve polynomials. Instead, our approach will be based on
the heat flow.

\medskip
One motivation for Theorem \ref{thm_149} is statistical. In \cite{Learn},
minimax optimal bounds are derived for learning $1$-Lipschitz functions
in high dimension under a log-concave design, assuming that it satisfies
a Gaussian-type rate of approximation for such functions, as ensured by
Theorem \ref{thm_149} in the $1$-strongly log-concave case.

\medskip
The second main result of the paper is a partial converse to
Theorem \ref{thm_149}. Of course, one cannot conclude from (\ref{eq_185})
that $\mu$ is strongly log-concave, the uniform probability measure on
an interval being a simple counterexample. Nevertheless, we prove that
if $\mu$ is log-concave and satisfies a Gaussian-type rate of approximation,
then it also satisfies a dimension-free log-Sobolev inequality.

\begin{theorem}\label{thm_182}
Let $\mu$ be a log-concave probability measure on $\RR^d$. Assume that for
some $K > 0$, for all $m \geq 0$ and all $f \in H^1(\mu)$,
\begin{equation}  E_m(\mu,f)^2 \leq \frac{K}{m+1} \int_{\RR^d} |\nabla f|^2 d \mu . \label{eq_185} \end{equation}
Then for any $f \in H^1(\mu)$,
$$ \ent_{\mu}(f^2) \leq CK \int_{\RR^d} |\nabla f|^2 d \mu , $$
where $C > 0$ is a universal constant.
\end{theorem}

\medskip
Here $\ent_{\mu}(g) = \int g \log g d \mu - (\int g d \mu) \log \int g d \mu$
for $g \geq 0$, with $0 \log 0 = 0$. In particular, by the Herbst argument
\cite{BGL}, all Lipschitz functions have subgaussian tails under $\mu$.

\subsection{The proof of Theorem \ref{thm_149}}

\medskip
Recall that the $H^{-1}$ norm of a centered function $h \in L^2(\mu)$
is defined by
\begin{equation}
\| h \|_{H^{-1}(\mu)} = \sup \left\{ \int h f d \mu : f \in H^1(\mu), \ \int |\nabla f|^2 d \mu \leq 1 \right\}. \label{eq_204}
\end{equation}
The starting point of our approach is to restate the polynomial approximation
property in terms of the $H^{-1}$ norm, by duality.

\begin{proposition}\label{prop_212}
Let $\mu$ be a probability measure on $\RR^d$ and let $F$ be a
closed subspace of $L^2(\mu)$ containing the constant functions.
For any $C > 0$, the following are equivalent:
\begin{enumerate}
\item For any $f \in H^1(\mu)$,
$$ \inf_{g \in F} \| f-g \|_{L^2(\mu)}^2 \leq C \int |\nabla f|^2 d \mu. $$
\item For any $h \in F^\perp$,
$$ \| h \|_{H^{-1}(\mu)}^2 \leq C \| h \|_{L^2(\mu)}^2. $$
\end{enumerate}
\end{proposition}

\begin{proof} By duality in $L^2(\mu)$,
\begin{equation}  \inf_{g \in F} \| f-g \|_{L^2(\mu)}
= \sup_{\substack{h \in F^\perp \\ \| h \|_{L^2(\mu)} \leq 1}} \int h f d \mu. \label{eq_1757} \end{equation}
It suffices to take the supremum of (\ref{eq_1757}) over all $f \in H^1(\mu)$ with
$\int |\nabla f|^2 d \mu \leq 1$ and interchange the two suprema.
\end{proof}

\medskip
In view of Proposition \ref{prop_212}, Theorem \ref{thm_149} is equivalent
to the following statement. For any $1$-strongly log-concave probability
measure $\mu$ and any $0 \neq h \in L^2(\mu)$ orthogonal to $\cP_m$,
\begin{equation}
R_{\mu}(h) := \frac{\| h \|_{H^{-1}(\mu)}^2}{\| h \|_{L^2(\mu)}^2} \leq \frac{1}{m+1}. \label{eq_244}
\end{equation}

\medskip
To prove (\ref{eq_244}), we build upon the work of Klartag and Putterman
\cite{KP} on spectral monotonicity under Gaussian convolution. Let $X$ be a random vector
with law $\mu$. For $s \geq 0$ consider
the evolution of $X$ along the heat flow,
$$ X_s = X + \sqrt{s} \, G, \qquad \qquad \mu_s = \Law(X_s), $$
where $G$ is a standard Gaussian independent of $X$. We view the heat
semigroup
$$ P_s f(x) = \EE f(x + \sqrt{s} \, G) $$
as an operator from $L^2(\mu_s)$ to $L^2(\mu)$. As in \cite{KP} we denote its adjoint by
$Q_s: L^2(\mu) \rightarrow L^2(\mu_s)$ and write
$$ h_s(x) = Q_s h(x) = \EE[h(X) | X_s = x]. $$
The crucial observation is that since $P_s$ maps $\cP_m$ onto itself,
$$ h \perp \cP_m \ \text{in} \ L^2(\mu) \qquad \Longleftrightarrow \qquad
h_s \perp \cP_m \ \text{in} \ L^2(\mu_s). $$
Klartag and Putterman showed that when $\mu$ is log-concave, the
Rayleigh quotient
$$ \bar R_{\mu_s}(h_s) = \frac{\int |\nabla h_s|^2 d \mu_s}{\int h_s^2 d \mu_s} $$
is non-increasing in $s$. We shall study instead the {\it dual} Rayleigh quotient
$$ R_{\mu_s}(h_s) = \frac{\| h_s \|_{H^{-1}(\mu_s)}^2}{\int h_s^2 d \mu_s}. $$
Under the same log-concavity assumption, one can show that $R_{\mu_s}(h_s)$
is non-decreasing in $s$. Moreover, our strong log-concavity assumption
allows for the following improvement.

\begin{proposition}\label{prop_284}
Let $\mu$ be a $1$-strongly log-concave probability measure on $\RR^d$
and let $0 \neq h \in L^2(\mu)$ be centered. Then
\begin{equation}  s \longmapsto \frac{1}{1+s} R_{\mu_s}(h_s) \label{eq_287} \end{equation}
is non-decreasing on $[0,\infty)$.
\end{proposition}

\medskip
Perhaps a more transparent formulation of Proposition \ref{prop_284}
is obtained by considering the Ornstein-Uhlenbeck flow. Write
$$ Y_t = e^{-t/2} X + \sqrt{1-e^{-t}} \, G, \qquad \nu_t = \Law(Y_t),
\qquad g_t(y) = \EE[h(X) | Y_t = y]. $$
Setting $s = e^t-1$, we have
$$ Y_t = \frac{X_s}{\sqrt{1+s}}, \qquad \qquad
g_t(Y_t) = \EE[h(X) | X_s] = h_s(X_s), $$
so that
\begin{equation}  R_{\nu_t}(g_t) = \frac{1}{1+s} R_{\mu_s}(h_s). \label{eq_306} \end{equation}
In other words, as $\mu$ evolves towards the standard Gaussian
measure along the Ornstein-Uhlenbeck flow, the quotient
$R_{\nu_t}(g_t)$ is non-decreasing. We may thus summarize the monotonicity
properties of the two Rayleigh quotients as follows.

\begin{proposition} Let $h \in H^1(\mu)$ be non constant and centered.
\begin{itemize}
\item If $\mu$ is log-concave, then $\bar R_{\mu_s}(h_s)$ is non-increasing and $R_{\mu_s}(h_s)$ is
non-decreasing along the heat flow.
\item If $\mu$ is $1$-strongly log-concave, then $\bar R_{\nu_t}(g_t)$ is non-increasing and $R_{\nu_t}(g_t)$ is
non-decreasing along the Ornstein-Uhlenbeck process.
\end{itemize}
\end{proposition}

\medskip
We shall only prove Proposition \ref{prop_284}, as it suffices for our purposes.
Indeed, start with a $1$-strongly log-concave measure $\mu$ and a non-zero
function $h \perp \cP_m$. Since the quotient is homogeneous, we may
normalize $g_t$ to have unit $L^2(\nu_t)$ norm. Heuristically, as $t$
tends to infinity, we should then obtain a function $g_\infty \in L^2(\gamma)$
of unit norm, still orthogonal to $\cP_m$. Thus, letting
$s$ tend to infinity in (\ref{eq_287}) and using (\ref{eq_306}),
we expect
$$ R_{\mu}(h) \leq R_{\gamma}(g_\infty) \leq \frac{1}{m+1}, $$
where the last inequality follows from (\ref{eq_76}) by duality.
This would prove Theorem \ref{thm_149}.

\medskip
The remainder of this paper is organized as follows. In Section \ref{sec2}
we prove Proposition \ref{prop_284}. In Section \ref{sec3} we justify the
passage to the limit and complete the proof of Theorem \ref{thm_149}.
In Section \ref{sec4} we prove Theorem \ref{thm_182} and discuss
the relation between approximation in $L^2$ and functional inequalities.

\medskip
We write $\| f \|_p$ for the $L^p$-norm of $f$ when the underlying measure
is clear from the context, and $\| \cdot \|_{HS}$ for the Hilbert-Schmidt
norm. We use $c$ and $C$ to denote positive universal constants whose
values may change from one line to the next.

\paragraph{ AI use statement.} All mathematical results in this paper
are due to the authors, except for those of Section \ref{sec4}, which
were conjectured by the authors and proved by an AI agent.

\paragraph{ Acknowledgements.} Both authors were supported by the Israel Science
Foundation (ISF grant No.~674/24).

\section{The dual Rayleigh quotient along the heat flow}
\label{sec2}

\medskip
In this section we prove Proposition \ref{prop_284}. Let $\mu$ be a $1$-strongly log-concave
probability measure on $\RR^d$ and let $h \in L^2(\mu)$ be nonzero and centered. By a standard approximation
argument, we may assume that $h$ grows at most polynomially at infinity. We use the notations of the introduction and
we further denote by $\rho = e^{-V}$ and $\rho_s = P_s \rho = e^{-V_s}$ the densities of
$\mu$ and $\mu_s$ respectively.

\medskip
The operator $Q_s$ acts on functions $h \in L^2(\mu)$ as
\begin{equation}  h_s = Q_s(h) = \frac{P_s(h \rho)}{P_s \rho}. \label{eq_370} \end{equation}

\medskip
Using the above, Klartag and Putterman \cite{KP} derived the following
evolution equation for $Q_s$.
$$ \frac{d}{ds} Q_s h = \frac{\Delta Q_s h}{2} - \nabla V_s \cdot \nabla Q_s h. $$
The functions $V_s$ and $h_s$ are smooth and all of their partial
derivatives in space and time grow at most polynomially at infinity,
locally uniformly in $s > 0$ (see \cite{KP}). Furthermore, denoting  $$ N(s) = \int h_s^2 d \mu_s, $$ we have
$$ N'(s) = - \int_{\RR^d} |\nabla h_s|^2 d \mu_s. $$

\medskip
We wish to compute the derivative of $R_{\mu_s}(h_s) = \frac{J(s)}{N(s)}$
where
$$ J(s) = \| h_s \|_{H^{-1}(\mu_s)}^2. $$
The strong log-concavity of $\mu$ will enter the picture as follows. By
Prekopa's theorem, orthogonal projections preserve strong
log-concavity. Applying this to the random vector $(X,G)$, we see that
$$ \frac{X_s}{\sqrt{1+s}} = \frac{X + \sqrt{s} \, G}{\sqrt{1+s}} $$
has a $1$-strongly log-concave distribution. In other words,
\begin{equation}  \nabla^2 V_s \geq \frac{1}{1+s} \id. \label{eq_391} \end{equation}
We denote by $L_s = \Delta - \nabla V_s \cdot \nabla$ the Laplace operator associated with $\mu_s$. Let $u_s$ solve the
Poisson equation $-L_s u_s = h_s$ and satisfy $\int u_s d \mu_s = 0$. The existence (and uniqueness) of $u_s$ is
standard and follows from the Poincar\'e inequality for $\mu_s$. Furthermore, the function $u_s$ and its derivatives
grow at most polynomially at infinity, see e.g \cite[Lemma 2.1 of version 1]{BKL}.

\begin{lemma}\label{lem_397}
For any $s > 0$,
$$ J'(s) = - \int_{\RR^d} \| \nabla^2 u_s \|_{HS}^2 d \mu_s. $$
\end{lemma}

\begin{proof} Viewing $J$ as a quadratic form, we use the variational formula
\begin{equation}
J(t) = \sup_{f \in H^1(\mu_t)} \left\{ 2 \int_{\RR^d} h_t f d \mu_t
- \int_{\RR^d} |\nabla f|^2 d \mu_t \right\}, \label{eq_406}
\end{equation}
which follows from (\ref{eq_204}) by optimizing over scalar multiples of $f$.
Since $-L_t u_t = h_t$, the supremum in (\ref{eq_406}) is attained
at $f = u_t$.

\medskip
Fix $s > 0$. By a simple ``envelope'' argument, we may differentiate (\ref{eq_406})
at $t = s$ keeping the maximizer $f = u_s$ fixed.

\medskip
Recall that $h_t = Q_t h = \frac{P_t(h \rho)}{P_t(\rho)}$. Therefore
$\partial_t (h_t \rho_t) = \partial_t P_t(h \rho) = \frac{1}{2} \Delta (h_t \rho_t)$. We compute
\begin{align*}
J'(s) &= \left. \frac{d}{dt} \right|_{t=s} \left( 2 \int_{\RR^d} h_t u_s \rho_t dx
- \int_{\RR^d} |\nabla u_s|^2 \rho_t dx \right) \\
&= \int_{\RR^d} \left[ u_s \Delta(h_s \rho_s) - \frac{1}{2} |\nabla u_s|^2 \Delta \rho_s \right] dx \\
&= \int_{\RR^d} \left[ h_s \Delta u_s - \frac{1}{2} \Delta |\nabla u_s|^2 \right] d \mu_s \\
&= \int_{\RR^d} \left[ \nabla u_s \cdot \nabla \Delta u_s - \frac{1}{2} \Delta |\nabla u_s|^2 \right] d \mu_s \\
&= -\int_{\RR^d} \| \nabla^2 u_s \|_{HS}^2 d \mu_s,
\end{align*}
where in the third line we used self-adjointness of the Laplacian on $L^2(dx)$ and in
the fourth we used the corresponding integration by parts for the Laplacian of $\mu_s$
$$ \int u L_s v d \mu_s = -\int \nabla u \cdot \nabla v d \mu_s, $$
and that $h_s = -L_s u_s$.
\end{proof}

\begin{proof}[Proof of Proposition \ref{prop_284}] By Bochner's formula and Lemma \ref{lem_397},
\begin{align}
N(s) &= \int_{\RR^d} (L_s u_s)^2 d \mu_s = \int_{\RR^d} \| \nabla^2 u_s \|_{HS}^2 d \mu_s
+ \int_{\RR^d} \langle (\nabla^2 V_s) \nabla u_s, \nabla u_s \rangle d \mu_s \nonumber \\
&= -J'(s) + \int_{\RR^d} \langle (\nabla^2 V_s) \nabla u_s, \nabla u_s \rangle d \mu_s
\geq -J'(s) + \frac{1}{1+s} \int |\nabla u_s|^2 d \mu_s \nonumber \\
&= -J'(s) + \frac{J(s)}{1+s}, \label{eq_443}
\end{align}
where we used that $\nabla^2 V_s \geq (1+s)^{-1} I_d$.

\medskip
We wish to show that $s \mapsto J(s) / ((1+s)N(s))$ is non-decreasing, which amounts to proving that
$$ \frac{J'(s)}{J(s)} - \frac{1}{1+s} \geq \frac{N'(s)}{N(s)}. $$
Rearranging the terms of (\ref{eq_443}), we have
$$ \frac{J'(s)}{J(s)} - \frac{1}{1+s} \geq -\frac{N(s)}{J(s)}. $$
To conclude, observe that
\begin{align*}
N(s) &= -\int_{\RR^d} h_s L_s u_s d \mu_s
= \int_{\RR^d} \nabla h_s \cdot \nabla u_s d \mu_s \\
&\leq \left( \int_{\RR^d} |\nabla h_s|^2 d \mu_s \right)^{1/2}
\left( \int_{\RR^d} |\nabla u_s|^2 d \mu_s \right)^{1/2} = \sqrt{-N'(s) J(s)}.
\end{align*}
Thus
$$ \frac{J'(s)}{J(s)} - \frac{1}{1+s} \geq -\frac{N(s)}{J(s)} \geq \frac{N'(s)}{N(s)}, $$
which is what we wanted.
\end{proof}

\section{The Gaussian limit}
\label{sec3}

\medskip
To conclude the proof of Theorem \ref{thm_149} it is more convenient to return to
the Ornstein-Uhlenbeck normalization of (\ref{eq_306}). Recall that
$$ Y_t = e^{-t/2} X + \sqrt{1-e^{-t}} \, G, \qquad \nu_t = \Law(Y_t),
\qquad g_t(y) = \EE[h(X) | Y_t = y]. $$
As $t$ gets large, $Y_t$ gets close to $G$, for example all moments of $Y_t$ converge to those of $G$. We now make
rigorous the heuristics provided in the introduction, without explicitly constructing $g_\infty$, and we prove
(\ref{eq_244})

\begin{proof}[Proof of Theorem \ref{thm_149}] Let $h \in L^2(\mu)$ be a non-zero function orthogonal to $\cP_m$. Then $g_t$ is
orthogonal to $\cP_m$ in $L^2(\nu_t)$. We will prove that
\begin{equation}
\| g_t \|_{H^{-1}(\nu_t)} \leq \left( \frac{1}{\sqrt{m+1}} + o(1) \right) \| g_t \|_{L^2(\nu_t)}. \label{eq_484}
\end{equation}

\medskip
Let $f$ be a smooth test function with $\EE |\nabla f(Y_t)|^2 \leq 1$, and set
$\tilde{f}(G) = \EE[f(Y_t) | G]$. As $t$ is large, $Y_t$ is roughly speaking close to $G$ so we expect $f$ and
$\tilde{f}$ to be close. Since $\mu$ is $1$-strongly log-concave, it satisfies the Poincar\'e inequality with constant
$1$. Applying this with $G$ fixed, we find that
\begin{equation}
\EE |f(Y_t) - \tilde{f}(G)|^2 = \EE \var(f(Y_t) | G)
\leq e^{-t} \EE |\nabla f(Y_t)|^2 \leq e^{-t}. \label{eq_493}
\end{equation}
Furthermore, by Jensen's inequality,
\begin{equation}
\EE |\nabla \tilde{f}(G)|^2 = (1-e^{-t}) \, \EE \left| \EE[\nabla f(Y_t) | G] \right|^2 \leq 1. \label{eq_499}
\end{equation}

\medskip
Adding a constant to $f$ if necessary, we may assume that $\EE \tilde{f}(G) = \EE f(Y_t) = 0$. Let $\Pi_m \tilde{f}$
be the orthogonal projection of $\tilde{f}$ onto $\cP_m$ in $L^2(\gamma)$.
By the Gaussian case (\ref{eq_76}) and (\ref{eq_499}),
\begin{equation}
\| \tilde{f}(G) - \Pi_m \tilde{f}(G) \|_{L^2} \leq \frac{1}{\sqrt{m+1}} \label{eq_507}
\end{equation}
Furthermore, using the Poincar\'e inequality for the Gaussian this time, we also have
$$ \| \Pi_m \tilde{f} \|_{L^2(\gamma)} \leq \| \tilde{f} \|_{L^2(\gamma)} \leq 1. $$

\medskip
Clearly $P(Y_t) \rightarrow P(G)$ in $L^2$ for any polynomial $P$. Since $\cP_m$ is finite-dimensional the
convergence happens uniformly over the unit ball of $\cP_m$. Therefore
$$ \| \Pi_m \tilde{f}(Y_t) - \Pi_m \tilde{f}(G) \|_{L^2} \leq \eps_t, $$
for some function $\eps_t \rightarrow 0$ as $t \rightarrow \infty$, which depends solely on $t$ and not on $f$.
Using (\ref{eq_493}) and (\ref{eq_507}) we conclude that
$$ \| f(Y_t) - \Pi_m \tilde{f}(Y_t) \|_{L^2} \leq e^{-t/2} + \frac{1}{\sqrt{m+1}} + \eps_t. $$
Now, since $g_t$ is orthogonal to $\Pi_m \tilde{f}$ in $L^2(\nu_t)$,
$$ \int g_t f d \nu_t = \int g_t (f - \Pi_m \tilde{f}) d \nu_t
\leq \left( e^{-t/2} + \frac{1}{\sqrt{m+1}} + \eps_t \right) \| g_t \|_{L^2(\nu_t)}. $$
The test function  $f$ being arbitrary, we have proved (\ref{eq_484}). Finally, by monotonicity,
$$ \sqrt{R_{\mu}(h)} \leq \sqrt{R_{\nu_t}(g_t)} \leq e^{-t/2} + \frac{1}{\sqrt{m+1}} + \eps_t. $$
Letting $t \rightarrow \infty$ concludes the proof of Theorem \ref{thm_149}
\end{proof}

\section{Functional inequalities and approximation properties.}
\label{sec4}

\medskip
The following proposition describes a connection between functional inequalities, and approximation in $L^2$. The
particular conclusion of Theorem \ref{thm_182} follows almost immediately, using known properties of polynomials
under log-concave distributions.

\begin{proposition}\label{prop_542}
Let $\mu$ be an absolutely continuous probability measure on $\RR^d$.
The following two assertions are equivalent.
\begin{enumerate}
\renewcommand{\labelenumi}{(\roman{enumi})}
\item There exist $A \geq 2$ and $C_1 > 0$ such that for any
$f \in H^1(\mu)$ and any integer $m \geq 0$ one can find $g \in L^4(\mu)$
satisfying
\begin{equation}
\| g \|_4 \leq A^m \| f \|_2 \qquad \text{and} \qquad
\int (f-g)^2 d \mu \leq \frac{C_1}{m+1} \int |\nabla f|^2 d \mu. \label{eq_549}
\end{equation}
For $m = 0$ we require $g$ to be constant.
\item There exists $C_2 > 0$ such that for any $f \in H^1(\mu)$,
\begin{equation}  \ent_{\mu}(f^2) \leq 2 C_2 \int |\nabla f|^2 d \mu. \label{eq_556} \end{equation}
\end{enumerate}
More precisely, if (i) holds with constants $A$ and $C_1$, then (ii)
holds with $C_2 = C \, C_1 \log A$. Conversely, if (ii) holds with constant
$C_2$, then (i) holds with $A = 2$ and $C_1 = C \, C_2$. Here $C > 0$ is a
universal constant.
\end{proposition}

\begin{proof} Assume (i). The case $m = 0$ is the Poincare inequality
with constant $C_1$. To establish the log-Sobolev inequality with constant $C_2 = CC_1 \log A$, we use a criterion
of Barthe, Cattiaux and Roberto \cite[Theorem 26]{BCR}, applied with $\vphi(x) = \log x$. It states that, for a measure satisfying a
Poincar\'e inequality, it is enough to prove that for any Borel set $B$ of measure $b = \mu(B) < 1/4$, and any smooth
function $f$ with $f \geq 1$ on $B$ and $\mu \{ f = 0 \} \geq 1/2$, 
\begin{equation}  b \log(2/b) \leq C_2 \int |\nabla f|^2 d \mu. \label{eq_570} \end{equation}
We first bound the $L^2$ norm of such a function $f$. By the Cauchy-Schwarz inequality,
$$ \left( \int f d \mu \right)^2 \leq \mu \{ f \neq 0 \} \| f \|_2^2 \leq \| f \|_2^2 / 2. $$
Therefore, using the Poincar\'e inequality,
$$ \| f \|_2^2 \leq 2 \var_{\mu}(f) \leq 2 C_1 \int |\nabla f|^2 d \mu. $$
Fix an integer $m \geq 0$ to be chosen later and let $g$ be as in (\ref{eq_549}).
\begin{align*}
\sqrt{b} &\leq \| \ind_B f \|_2 \leq \| f-g \|_2 + \| \ind_B g \|_2 \\
&\leq \| f-g \|_2 + b^{1/4} \| g \|_4 \\
&\leq \left( \frac{1}{\sqrt{m+1}} + \sqrt{2} \, b^{1/4} A^m \right)
\left( C_1 \int |\nabla f|^2 d \mu \right)^{1/2}.
\end{align*}
Taking $m = \lfloor \log(1/b)/(8 \log A) \rfloor$ we have
$b^{1/4} A^m \leq b^{1/8}$, so that both terms in parentheses are bounded
by $C \sqrt{\log A/\log(2/b)}$. This proves (\ref{eq_570}).

\medskip
Conversely, assume (ii). For $m = 0$ it is well known that the log-Sobolev inequality (\ref{eq_556}) implies a
Poincar\'e inequality with constant $C_2$, so that we may take $g = \int f d \mu$. For $m \geq 1$ let us normalize
$f$ so that $\| f \|_2 = 1$ and simply take
$$ g = f \ind_{\{ |f| \leq 2^m \}}. $$
Clearly $\| g \|_4 \leq 2^m$. It remains to bound the distance from $f$ to $g$ using the log-Sobolev inequality.
\begin{align*}
\ent_{\mu}(f^2) &= \int f^2 \log f^2 d \mu - \| f \|_2^2 \log \| f \|_2^2 \\
&= \int (f^2 \log f^2 - f^2 + 1) d \mu \\
&\geq (2m \log 2 - 1) \int_{\{ |f| > 2^m \}} f^2 d \mu \\
&= (2m \log 2 - 1) \int (f-g)^2 d \mu \\
&\geq c (m+1) \int (f-g)^2 d \mu,
\end{align*}
where we used the elementary inequalities $x \log x - x + 1 \geq 0$ for
$x \geq 0$ and $2m \log 2 - 1 \geq c(m+1)$ for $m \geq 1$.
\end{proof}

\begin{remark} Suppose that $d \mu = e^{-V} dx$ with $V: \RR^d \rightarrow \RR$ smooth and set
$L = \Delta - \nabla V \cdot \nabla$. In proving that (ii) $\Rightarrow$ (i), instead of the truncation
$g = f \ind_{\{ |f| \leq 2^m \}}$ we may also take the spectral projection of $f$ onto the bottom of the spectrum
$g = \ind_{[0,m/C_2]}(-L)f$. The error bound follows trivially, while the $4$-th moment of $g$ may be controlled
using hypercontractivity :
$\| g \|_4 \leq 3^{m/2} \| g \|_2 \leq 2^m \| f \|_2$. Details are left to the reader.
\end{remark}

\begin{proof}[Proof of Theorem \ref{thm_182}] Assume that $\mu$ is log-concave and that for any integer $m$ and smooth $f$,
$$ \| f - Proj_{\cP_m}(f) \|_2^2 \leq \frac{K}{m+1} \int |\nabla f|^2 d \mu. $$
Fix $f$ and $m$ and write $P = Proj_{\cP_m}(f)$. By the reverse H\"older inequality of
Bourgain \cite{Bourgain} and Bobkov \cite{Bob},
$$ \| P \|_4 \leq A^m \| P \|_2 \leq A^m \| f \|_2 $$
for a universal constant $A \geq 2$. The theorem follows
from Proposition \ref{prop_542}.
\end{proof}

\begin{remark} Let $0 \leq \theta \leq 1$. By similar arguments one can show for example that if
$\mu$ is log-concave and
$$ E_m(\mu,f)^2 \leq \frac{K}{(m+1)^\theta} \int |\nabla f|^2 d \mu
\qquad \qquad (m \geq 0, \ f \in H^1(\mu)), $$
then $\mu$ satisfies the Latala-Oleszkiewicz inequality \cite{LO}
\begin{equation}
\| f \|_2^2 - \| f \|_p^2 \leq C_2 (2-p)^\theta \int |\nabla f|^2 d \mu
\qquad \qquad (1 < p < 2, \ f \in H^1(\mu)) \label{eq_639}
\end{equation}
with $C_2 = CK$.
\end{remark}

\end{document}